\documentclass[11pt,a4paper]{article}

\usepackage[a4paper,margin=25mm]{geometry}
\usepackage{amsmath,amssymb,amsthm}
\usepackage{microtype}
\usepackage[hidelinks]{hyperref}

\hypersetup{
  pdftitle={Large values of self Rankin--Selberg L-functions on the critical line},
  pdfsubject={Large values of Rankin--Selberg L-functions}
}

\numberwithin{equation}{section}

\newtheorem{theorem}{Theorem}[section]
\newtheorem{corollary}[theorem]{Corollary}
\newtheorem{proposition}[theorem]{Proposition}
\newtheorem{lemma}[theorem]{Lemma}

\makeatletter
\renewcommand{\section}{\@startsection{section}{1}{\z@}%
  {-3.5ex \@plus -1ex \@minus -.2ex}%
  {2.3ex \@plus .2ex}%
  {\centering\normalfont\Large\bfseries}}
\makeatother

\newcommand{\R}{\mathbb R}

\newcommand{\cM}{\mathcal M}
\newcommand{\cP}{\mathcal P}
\newcommand{\e}{\mathrm e}
\newcommand{\dd}{\,\mathrm d}
\newcommand{\sym}{\operatorname{sym}}

\title{Large values of Rankin-Selberg \(L\)-functions on the critical line}
\author{Feng Chen and Shengbo Zhao\textsuperscript{*}}
\date{}

\begin{document}
\maketitle

\begin{abstract}
We establish an unconditional large value of Rankin–Selberg \(L\)-function associated with a fixed Hecke–Maass cusp form for \(\mathrm{SL}_2(\mathbb Z)\) on the critical line. The bound is on the same exponential scale as that of de la Bretèche and Tenenbaum for the Riemann zeta function, with an explicit leading constant. As a consequence, we obtain a dichotomy between large values of the symmetric-square \(L\)-function on this scale and an improvement of the leading constant in the lower bound for the maximum of the Riemann zeta function. Our proof combines the resonance method with weighted GCD sums and moment estimates for Hecke eigenvalues at primes. 
\end{abstract}



\section{Introduction}

The study of large values of \(L\)-functions is a classical topic in analytic number theory. The resonance method introduced by Soundararajan \cite{Soundararajan2008} has proved to be a powerful tool in this direction. In particular, its application to the Riemann zeta function on the critical line substantially improved an earlier conditional result of Montgomery \cite{Montgomery1977}.

A further development came from the connection between the resonance method and GCD sums. Building on Hilberdink's observation \cite{Hilberdink2009} of this connection, Aistleitner \cite{Aistleitner2016} combined estimates for large GCD sums with a modified resonance argument. This approach yielded a new proof, with an improved constant, of Montgomery's results in \cite{Montgomery1977} for \(\zeta(\sigma+it)\) in the range \(1/2<\sigma<1\). On the critical line, Bondarenko and Seip \cite{BondarenkoSeip2017,BondarenkoSeip2018} further developed this approach by combining long resonators with weighted GCD sums, obtaining a lower bound involving an additional iterated logarithm. Subsequently, de la
Bret\`eche and Tenenbaum \cite{deLaBretecheTenenbaum2019} established a sharp asymptotic formula for maximal GCD sums, which led to a further improvement in the lower bound for the maximum of \(\zeta(1/2+it)\). More precisely, they proved that, for every fixed \(0\leq\delta<1\) and sufficiently large \(T\), 
\[
 \max_{T^\delta\leq t\leq T}\left|\zeta\!\left(\frac{1}{2}+it\right)\right|
 \geq
 \exp\!\left(
 \left(\sqrt{2(1-\delta)}+o(1)\right)
 \sqrt{\frac{\log T\log_3T}{\log_2T}}
 \right).
\]
Here and throughout, we write $\log_j$ for the $j$-th iterated logarithm, such as 
\(\log_2 x :=\log\log x\) and \(\log_3 x:=\log\log\log x\).

The resonance method has also been extended to broader classes of \(L\)-functions. In particular, Aistleitner and Pańkowski \cite{AistleitnerPankowski2017} obtained lower bounds for \(L\)-functions in the Selberg class by means of the resonance method and Diophantine approximation. 

In the setting of Rankin–Selberg \(L\)-functions, Dixit and Mahatab \cite{Dixit2021} obtained lower bounds for the values of Rankin–Selberg \(L\)-functions of the form \(L(s,f\times f)\) on the \(1\)-line, as an application of a general result for a family of \(L\)-functions with a pole at \(s=1\). 

On the critical line, Cui and Yang \cite{CuiYang2022} investigated large values of Rankin–Selberg \(L\)-functions associated with holomorphic cusp forms. Assuming the generalized Riemann hypothesis (GRH), they proved that, for every fixed \(0\leq\delta<1\),
\[\max_{T^\delta\leq t\leq T}\left|L\left(\frac{1}{2}+it,f\times f\right)\right|
\geq\exp\left(C\sqrt{\frac{\log T\log_3 T}{\log_2 T}}\right),\]
where
\[C\leq \mathcal X\sqrt{1-\delta},\qquad
\mathcal X=\frac{2}{\pi}\int_0^{\pi/3}\sin^2\theta\,d\theta
=\frac{1}{3}-\frac{\sqrt3}{4\pi}.\]

Moreover, Peyrot \cite{Peyrot2020} studied large values on the critical line of the \(L\)-function associated with an even Hecke–Maass eigenform \(f\) for \(\mathrm{SL}_2(\mathbb Z)\). He proved that, for sufficiently large \(T\), there exists \(t\in[T/2,2T]\) such that
\[\log\left|L\left(\frac{1}{2}+it,f\right)\right|\geq(1+o(1))\sqrt{\frac{\log T}{\log_2 T}}.\]
In fact, Peyrot's result also allows the argument of the \(L\)-function to be prescribed. In this paper, we study the large values of the Rankin–Selberg \(L\)-function associated with a fixed Hecke–Maass cusp form. More precisely, we establish the following unconditional lower bound.

\begin{theorem}
\label{thm:main}
Let \(\phi\) be a fixed Hecke--Maa\ss{} cusp form for
\(\mathrm{SL}_2(\mathbb Z)\) with trivial central character.   Then,
for every fixed \(0\leq\delta<1\),
\begin{equation*} 
    \liminf_{T\to\infty} \left(\log\max_{T^\delta\leq t\leq T}
\left|L\!\left(\frac{1}{2}+it,\phi\times\phi\right)\right|\right)\bigg/\left(\sqrt{\frac{\log T \log_3 T}{\log_2 T}}\right) \geq 2\sqrt{1-\delta}.
\end{equation*}
\end{theorem}

In contrast to the conditional result of Cui and Yang \cite{CuiYang2022} for holomorphic cusp forms, Theorem~\ref{thm:main} establishes an unconditional
lower bound in the Hecke--Maass setting. Moreover, our lower bound has a substantially larger leading constant on the same exponential scale.

Factorization identities provide another way to study large values of individual \(L\)-functions. Bondarenko, Darbar, Hagen, Heap and Seip \cite{BondarenkoEtAl2023} applied the factorization of the Dedekind zeta function of a cyclotomic field to establish a dichotomy between large values of the Riemann zeta function and those of Dirichlet \(L\)-functions. More recently, Heap and Li \cite{HeapLi2024} established simultaneous large values of distinct automorphic \(L\)-functions on the critical line. In particular, under GRH, their results apply to the pair \(\zeta(s)\) and \(L(s,\sym^2\phi)\). It follows that, for every \(0<c<1/2\) and sufficiently large \(T\), there exists \(t\in[T,2T]\) such that
\[\min\left\{\left|\zeta\left(\frac{1}{2}+it\right)\right|,
\left|L\left(\frac{1}{2}+it,\sym^2\phi\right)\right|
\right\}\geq\exp\left(c\sqrt{\frac{\log T}{\log_2 T}}\right).\]

In the present setting, the factorization \(L(s,\phi\times\phi)=\zeta(s)L(s,\sym^2\phi)\) allows us to obtain an unconditional dichotomy for these two factors. More precisely, we have the following consequence of Theorem \ref{thm:main}.

\begin{corollary}
\label{cor:alternative}
Let \(\phi\) be as in Theorem~\ref{thm:main}, and let \(0\leq\delta<1\). For any \(a,b>0\) satisfying
\begin{equation}
 a+b<2\sqrt{1-\delta},
 \label{eq:threshold}
\end{equation}
there exists, for every sufficiently large \(T\), a \(t\in[T^\delta,T]\) such that
\begin{equation}\label{eq:alternative}
    \max\left\{
\frac{1}{a}\log\left|L\left(\frac{1}{2}+it,\operatorname{sym}^2\phi\right)\right|,
\frac{1}{b}\log\left|\zeta\left(\frac{1}{2}+it\right)\right|
\right\}
\geq
\sqrt{\frac{\log T\log_3 T}{\log_2 T}}.
\end{equation}
\end{corollary}

Although Corollary \ref{cor:alternative} does not determine which of the two alternatives holds, both are of considerable interest. Taking \(\delta=0\), \(a=1/2-\varepsilon\) and \(b=3/2\), with any fixed \(0<\varepsilon<1/2\), we obtain the following dichotomy: either the symmetric-square \(L\)-function attains large values on the scale \(\exp(c\sqrt{\log T\log_3 T/\log_2 T})\) for some \(c>0\) and all sufficiently large \(T\), or the Riemann zeta function attains large values with a leading constant \(3/2\). The former goes beyond the exponential scale of the bound of Heap and Li \cite{HeapLi2024}, while the latter exceeds the leading constant \(\sqrt{2}\) in the bound of de la Bretèche and Tenenbaum \cite{deLaBretecheTenenbaum2019}.

The proof of Theorem \ref{thm:main} combines the resonance method with the GCD-sum construction of de la Bretèche and Tenenbaum \cite{deLaBretecheTenenbaum2019}. By exploiting the non-negativity of the Dirichlet coefficients and estimates for their second and third moments at primes, we construct a weighted resonator without requiring a uniform pointwise bound for the prime coefficients. A suitable convolution formula then enables us to detect large values on the critical line.

\section{Preliminaries}

\subsection[Rankin-Selberg L-function]{Rankin-Selberg \(L\)-function}

Let \(\phi\) be as in Theorem~\ref{thm:main}, and let $\lambda_\phi(n)$ denote its normalized Hecke eigenvalues. These eigenvalues are real and satisfy the Hecke relation
\begin{equation}\label{eq:Hecke relation}
 \lambda_\phi(m)\lambda_\phi(n)
 =\sum_{d\mid(m,n)}\lambda_\phi\Big(\frac{mn}{d^2}\Big).
\end{equation}

For $\Re s>1$, the associated Rankin--Selberg
$L$-function is given by
\[
L(s,\phi\times\phi)
=\sum_{n\geq1}\frac{\lambda_{\phi\times\phi}(n)}{n^s}
=\prod_p
\left(1-\frac{\alpha_p^2}{p^s}\right)^{-1}
\left(1-\frac{1}{p^s}\right)^{-2}
\left(1-\frac{\alpha_p^{-2}}{p^s}\right)^{-1},
\]
where $\alpha_p,\alpha_p^{-1}$ are the Satake parameters of $\phi$ at $p$. By the Euler product above, we have
\[L(s,\phi\times\phi)=\zeta(s)L(s,\operatorname{sym}^2\phi)
=\zeta(2s)\sum_{n\geq1}\frac{\lambda_\phi(n)^2}{n^s}.\]
Consequently,
\[ \lambda_{\phi\times\phi}(n)=\sum_{d^2\mid n}\lambda_\phi\Big(\frac{n}{d^2}\Big)^2.\]
In particular, $\lambda_{\phi\times\phi}(n)$ is nonnegative and multiplicative, and
\begin{equation}\label{eq:prime-coefficient}
\lambda_{\phi\times\phi}(p)=\lambda_\phi(p)^2.
\end{equation}

Furthermore, the function $L(s,\phi\times\phi)$ admits a meromorphic continuation to $\mathbb C$ with a simple pole at $s=1$. We first record a standard growth estimate for $L(s,\phi\times\phi)$.

\begin{lemma}
\label{prop:analytic}
There exists a constant \(d=d_\phi\geq0\) such that, uniformly for
\(
 1/2\leq\sigma\leq 3/2,
 \, |t|\geq2,
\)
one has
\begin{equation*}
 \left|L(\sigma+it,\phi\times\phi)\right|
 \ll_\phi (1+|t|)^d.
\end{equation*}
\end{lemma}

\begin{proof}
This follows from the functional equation for the completed
Rankin--Selberg \(L\)-function, Stirling's formula for its archimedean
gamma factors, and the Phragmén--Lindelöf principle; see
\cite[Chapter~5]{IwaniecKowalski2004}.
\end{proof}

The construction of the weighted resonator in the next section relies on estimates for the second and third moments of the prime coefficients. We record these estimates in the following lemma.
\begin{lemma}
\label{prop:prime-moments}
As \(x\to\infty\), we have
\begin{align}\label{eq:second-moment}
     \sum_{p\leq x}\lambda_{\phi\times\phi}(p)^2=(2+o(1))\frac{x}{\log x},
\end{align}
and
\begin{align}\label{eq:third-moment}
    \sum_{p\leq x}\lambda_{\phi\times\phi}(p)^3\leq(5+o(1))\frac{x}{\log x}.
\end{align}
\end{lemma}

\begin{proof}
By \cite[Lemma~4.1]{LuoZhou2019}, we have
\[
\sum_{p\leq x}(\lambda_\phi(p)^2-1)
=o\left(\frac{x}{\log x}\right) \quad \text{and}\quad
\sum_{p\leq x}
(\lambda_\phi(p)^4-3\lambda_\phi(p)^2+1)
=o\left(\frac{x}{\log x}\right).
\]
Together with the prime number theorem, these give
\[
\sum_{p\leq x}\lambda_\phi(p)^2
=(1+o(1))\frac{x}{\log x},
\qquad
\sum_{p\leq x}\lambda_\phi(p)^4
=(2+o(1))\frac{x}{\log x}.
\]
Then, combining with \eqref{eq:prime-coefficient} gives \eqref{eq:second-moment}. Moreover, by \cite[Remark~4.3]{LuoZhou2019}, we have
\[
\sum_{p\leq x}
(\lambda_\phi(p)^3-2\lambda_\phi(p))^2
\leq(1+o(1))\frac{x}{\log x}.
\]
Hence
\[\sum_{p\leq x}\lambda_{\phi\times\phi}(p)^3=\sum_{p\leq x}\lambda_\phi(p)^6\leq(5+o(1))\frac{x}{\log x},\]
which proves \eqref{eq:third-moment}.
\end{proof}

\subsection[A convolution formula]{A convolution formula}

Fix $0<\delta<1$ and $0<\varepsilon<1-\delta$. Put \(N=\lfloor T^{1-\delta-\epsilon}\rfloor\) and \(B=\left(\log T\right)^{3/4}\). Let $\psi\in C_c^\infty((-1,1))$ be a real and even function satisfying $0\leq\psi\leq1$ and $\psi(v)=1$ for $|v|\leq1/2$. Define
\[ K(z)=\frac{B}{2\pi}\int_{-1}^{1}\psi(v)\e^{iBzv}\,\dd v.\]
Then $\widehat K(\xi)=\psi(\xi/B)$. Repeated integration by parts gives, for any fixed \(A\geq0\),
\begin{equation}
 \lvert K(x+iy)\rvert
 \ll_{A,\psi}B\e^{B\lvert y\rvert}(1+B\lvert x\rvert)^{-A}.
 \label{eq:kernel-bound}
\end{equation}

Consider the Dirichlet polynomial
\[ P(t)=\sum_{n\geq1}\frac{\lambda_{\phi\times\phi}(n)\widehat K(\log n)}{n^{1/2+it}}.\]
By the support of $\widehat K$ and the non-negativity of $\lambda_{\phi\times\phi}(n)$, we have, uniformly for $t\in\mathbb R$,
\begin{align}
     \label{eq:P-bound}
      \lvert P(t)\rvert\leq\sum_{n\leq\e^B}\frac{\lambda_{\phi\times\phi}(n)}{ n^{1/2}}
 \leq\e^B\sum_{n\geq1}\frac{\lambda_{\phi\times\phi}(n)}{n^{3/2}}=\e^B L\!\left(\frac{3}{2},\phi\times\phi\right)
 =T^{o(1)}.
\end{align}

The following lemma relates $P(t)$ to the maximum of $L(s,\phi\times\phi)$ on the critical line.
\begin{lemma}\label{lem:localization}
Uniformly for $2T^\delta\leq |t|\leq T/2$, we have
\begin{equation*}
|P(t)|\ll_\psi
\max_{T^\delta\leq u\leq T}
\left|L\left(\frac{1}{2}+iu,\phi\times\phi\right)\right|
+o(1).
\end{equation*}
\end{lemma}

\begin{proof}
Since $P(-t)=\overline{P(t)}$, it suffices to consider $2T^\delta\leq t\leq T/2$. By Fourier inversion and absolute convergence,
\[
P(t)=\int_{\mathbb R-i}
L\left(\frac12+it+iz,\phi\times\phi\right)
K(z)\,dz.
\]
Using Lemma 2.1 and \eqref{eq:kernel-bound}, we shift the line
of integration to $\mathbb R$, picking up the residue at $z=-t-i/2$. Thus,
\[P(t)=\int_{\mathbb R}L\left(\frac12+it+iz,\phi\times\phi\right)
K(z)\,dz+ O_{A,\phi,\psi}\left(B^{1-A}e^{B/2}T^{-A\delta}\right).\]

Moreover, by Lemma 2.1 and \eqref{eq:kernel-bound},
\begin{align*}
 \int_{|z|>T^\delta/2}\left|L\left(\frac12+it+iz,\phi\times\phi\right)
K(z)\right|\,dz &   \ll_{A,\phi,\psi}B^{1-A}T^d\int_{T^\delta/2}^{\infty}z^{d-A}\,dz \\
&\quad \ll_{A,\phi,\psi}B^{1-A}T^{d-\delta(A-d-1)}.
\end{align*}
Taking $A>d+1+d/\delta$, we obtain
\[
P(t)=\int_{-T^\delta/2}^{T^\delta/2}
L\left(\frac12+it+iz,\phi\times\phi\right)
K(z)\,dz+o(1).
\]
The result follows from the substitution $u=t+z$
and the estimate
\[
\int_{\mathbb R}|K(z)|\,dz\ll_\psi1.
\]
\end{proof}

\section{A weighted GCD sum}

In the present argument it suffices to consider the subsum
\begin{equation}
 S_{1/2}^{*}(\cM,\lambda_{\phi\times\phi};\beta)
 =\sum_{\substack{m,n\in\cM,\ m\mid n\\
                   \mu^2(n/m)=1,\ \log(n/m)\leq B/2}}
 \frac{\lambda_{\phi\times\phi}(n/m)\beta(m)\beta(n)}{\sqrt{n/m}}.
 \label{eq:gcd-subsum}
\end{equation}
Here \(\mu(n)\) denotes the M\"obius function, and $\beta(n)$ is a non-negative weight function to be specified below.

\subsection{Construction of the set \texorpdfstring{\(\cM\)}{M}}

Following \cite[Section~2.2]{deLaBretecheTenenbaum2019}, put
\(J=\lfloor(\log_2N)^{1-\varepsilon}\rfloor\) and define the set
\[ \cP_k  =\{p:\e^k\log N\log_2N<p\leq\e^{k+1}\log N\log_2N\},
 \qquad 1\leq k\leq J.\]
Let \(\cP=\bigcup_{k\leq J}\cP_k\). By using the prime number theorem and
Lemma~\ref{prop:prime-moments}, we have, uniformly for \(1\leq k\leq J\),
\[    \lvert\cP_k\rvert=(\e-1+o(1))\e^k\log N,\]
and
\[    \sum_{p\in\cP_k}\frac{\lambda_{\phi\times\phi}(p)^2}{p}=\left(2+o(1)\right)\frac{1}{\log_2N}.\]
Indeed, if \(y=\e^k\log N\log_2N\), then
\(\log y=\log_2N+\log_3N+k\sim\log_2N\) uniformly in this range, and
the result follows by partial summation from \eqref{eq:second-moment}.

Put \(H_N=(\log_3N)^{1/4}\). By \eqref{eq:third-moment},
\[ \sum_{\substack{p\in\cP_k\\\lambda_{\phi\times\phi}(p)>H_N}}
 \frac{\lambda_{\phi\times\phi}(p)^2}{p}
 \leq\frac{1}{yH_N}\sum_{p\leq\e y}\lambda_{\phi\times\phi}(p)^3
 \ll_\phi\frac{1}{H_N\log y}
 =o\!\left(\frac{1}{\log_2N}\right),\]
and then
\begin{equation}
 \sum_{\substack{p\in\cP_k\\\lambda_{\phi\times\phi}(p)\leq H_N}}
 \frac{\lambda_{\phi\times\phi}(p)^2}{p}
 =(2+o(1))\frac{1}{\log_2N}.
 \label{eq:truncated-block-second-moment}
\end{equation}

Following the weighted resonator constructions in
\cite{BondarenkoEtAl2023,BondarenkoSeip2017}, define a non-negative
multiplicative function \(g\) by
\begin{equation*}
 g(p)=
 \begin{cases}
 \displaystyle
 \frac{\lambda_{\phi\times\phi}(p)}{2\sqrt p\,(\log p-\log_2N-\log_3N)}
 \sqrt{\frac{\log N\log_2N}{\log_3N}},
 &p\in\cP,\ \lambda_{\phi\times\phi}(p)\leq H_N,\\[3mm]
 0,&\text{otherwise}.
 \end{cases}
\end{equation*}
We introduce the following three estimates for later use. Combining the bound derived from the definition of \(\cP_k\) with \eqref{eq:truncated-block-second-moment} gives
\begin{equation}
 \sum_{p\in\cP_k}g(p)^2 \leq(1+o(1))\frac{\log N}{2k^2\log_3N}.
 \label{eq:g-square-block}
\end{equation}
Moreover, for every \(p\in\cP_k\), we obtain
\begin{equation}
 0\leq g(p)
 \leq\frac{H_N\e^{-k/2}}{2k\sqrt{\log_3N}}
 \ll(\log_3N)^{-1/4}=o(1),
 \label{eq:g-small}
\end{equation}
and
\begin{equation}
 \sup_{p\in\cP}\frac{\lambda_{\phi\times\phi}(p)g(p)}{\sqrt p}
 \ll\frac{H_N^2}{\sqrt{\log N\log_2N\log_3N}}
 =\frac{1}{\sqrt{\log N\log_2N}}=o(1).
 \label{eq:cross-small}
\end{equation}

We now turn to the construction of the set \texorpdfstring{\(\cM\)}{M}. Let
\[
 W_k=\prod_{p\in\cP_k}p,
 \qquad
 W=\prod_{k\leq J}W_k,
 \qquad
 J_k=2\left\lfloor
 \left(1+\frac{\varepsilon}{2}\right)
 \frac{\log N}{2k^2\log_3N}
 \right\rfloor,
\]
and choose the sets of integers
\[    \cM_k=\left\{m=\frac{\ell}{q}W_k:\ \ell q\mid W_k,
          \ \omega(\ell),\omega(q)\leq \frac{J_k}{2}\right\},\]
and
\[\cM=\left\{m=\prod_{k\leq J}m_k:\ m_k\in\cM_k\right\}.\]
Here $\omega(n)$ denotes the number of distinct prime factors of $n$. This is the construction of de la Bret\`eche and Tenenbaum \cite{deLaBretecheTenenbaum2019} with
\(u=\e\), \(a=1+\varepsilon/2\), and \(\gamma=1-\varepsilon\). For each $m\mid W^2$, its unique representation $m=W\ell/q$, with $\ell q\mid W$, allows us to define
\[    \beta(m)=g(\ell)g(q).\]
Thus the exponents $0,1,2$ of a prime $p\mid W$ correspond to the local weights $g(p),1,g(p)$, respectively.

\begin{lemma}
\label{lem:M-size}
For all sufficiently large \(T\), we have \(\lvert\cM\rvert\leq N\), and
\[ 1\leq\sum_{m\in\cM}\beta(m)^2 \leq\prod_{p\in\cP}\bigl(1+2g(p)^2\bigr).\]
\end{lemma}

\begin{proof}
Since \(a\gamma\log u<1\),
the bound \(\lvert\cM\rvert\leq N\) follows from
\cite[Lemma~2.2]{deLaBretecheTenenbaum2019}.
For the second assertion, \(W\in\cM\) and \(\beta(W)=1\).  Removing the caps on
the prime factors and summing the three local square weights gives
\[
 \sum_{m\mid W^2}\beta(m)^2
 =\prod_{p\in\cP}\bigl(1+2g(p)^2\bigr).
\]
\end{proof}

\subsection{Estimation of the weighted subsum}

\begin{proposition}
\label{prop:weighted-subsum}
With the above choices, as \(T\to\infty\),
\begin{equation*}
  S_{1/2}^{*}(\cM,\lambda_{\phi\times\phi};\beta)
 \geq
 \exp\!\left(
 \bigl(2(1-\varepsilon)+o(1)\bigr)
 \sqrt{\frac{\log N\log_3N}{\log_2N}}
 \right)\sum_{m\in\cM}\beta(m)^2.
\end{equation*}
\end{proposition}

\begin{proof}
We enlarge the sum in \eqref{eq:gcd-subsum} by allowing \(m,n\)
to range over all divisors of \(W^2\) and dropping the restriction
\(\log(n/m)\leq B/2\).
The conditions \(m\mid n\) and \(\mu^2(n/m)=1\) can be
imposed prime by prime. By multiplicativity of
\(\lambda_{\phi\times\phi}\) and the product definition of \(\beta\),
we define
\begin{align}
 U
 =\sum_{\substack{m,n\mid W^2,\ m\mid n\\\mu^2(n/m)=1}}
 \frac{\lambda_{\phi\times\phi}(n/m)\beta(m)\beta(n)}{\sqrt{n/m}}
 =\prod_{p\in\cP}
 \left(1+2g(p)^2+\frac{2\lambda_{\phi\times\phi}(p)g(p)}{\sqrt p}\right).
 \label{eq:U}
\end{align}
Indeed, the possible pairs \((v_p(m),v_p(n))\) are
\((1,1),(0,0),(2,2),(0,1),(1,2)\).  The first three pairs contribute
\(1,g(p)^2,g(p)^2\), while the last two contribute
\(\lambda_{\phi\times\phi}(p)g(p)/\sqrt p\) each. 

We record the two estimates needed to remove the unwanted terms. Combining
\eqref{eq:truncated-block-second-moment} with the definition of \(g\) implies that
\begin{equation}
 \frac{1+o(1)}{k+1}
 \sqrt{\frac{\log N}{\log_2N\log_3N}}
 \leq
 \sum_{p\in\cP_k}\frac{\lambda_{\phi\times\phi}(p)g(p)}{\sqrt p}
 \leq
 \frac{1+o(1)}{k}
 \sqrt{\frac{\log N}{\log_2N\log_3N}}.
 \label{eq:cross-block}
\end{equation}
As both harmonic sums have the same leading term, summing gives
\begin{equation}
 \sum_{p\in\cP}\frac{2\lambda_{\phi\times\phi}(p)g(p)}{\sqrt p}
 =\bigl(2(1-\varepsilon)+o(1)\bigr)
 \sqrt{\frac{\log N\log_3N}{\log_2N}}.
 \label{eq:cross-total}
\end{equation}

We now apply Rankin's trick to the block restrictions.  Fix \(k\), an
endpoint \(m\) or \(n\), and one of the exponents \(0\) or \(2\).  Let \(X\)
be the number of primes in \(\cP_k\) with that exponent at the chosen
endpoint.  These four choices correspond to the four conditions on the
numerator and denominator of the two endpoints in \(\cM_k\). At a prime \(p\), the sum of the local weights with the specified exponent
is a number \(V_p\) satisfying
\[
 0\leq V_p\leq g(p)^2+\frac{\lambda_{\phi\times\phi}(p)g(p)}{\sqrt p}.
\]
For simplicity of notation, we write 
\[
 D_p=1+2g(p)^2+\frac{2\lambda_{\phi\times\phi}(p)g(p)}{\sqrt p}.
\]
Since \(X\) and \(J_k/2\) are integers, for \(b>1\) we have
\[
 \mathbf{1}_{\{X>{J_k}/{2}\}}\leq b^{X-{J_k}/{2}-1}.
\]
Applying Rankin’s trick prime by prime gives
\begin{align*}
    \frac{1}{U}
 \sum_{\substack{m,n\mid W^2,\ m\mid n\\ \mu^2(n/m)=1,\ X>{J_k}/{2}}}&
 \frac{\lambda_{\phi\times\phi}(n/m)\beta(m)\beta(n)}{\sqrt{n/m}} \\
 &\qquad\le \frac{b^{-{J_k}/{2}-1}}{U} \sum_{\substack{m,n\mid W^2,\ m\mid n\\ \mu^2(n/m)=1}} b^X  \frac{\lambda_{\phi\times\phi}(n/m)\beta(m)\beta(n)}
      {\sqrt{n/m}}.
\end{align*}
Then, by \eqref{eq:U}, the right-hand side equals
\begin{align}
     b^{-{J_k}/{2}-1} \prod_{p\in\cP_k}\left(1+(b-1)\frac{V_p}{D_p}\right)\leq
 b^{-{J_k}/{2}-1}
 \exp\!\left((b-1)\sum_{p\in\cP_k}\frac{V_p}{D_p}\right),
 \label{eq:rankin-block}
\end{align}
Here we used \(1+x\leq \e^x\). By \eqref{eq:g-square-block} and \eqref{eq:cross-block},
\[
 \sum_{p\in\cP_k}\frac{V_p}{D_p}
 \leq(1+o(1))\frac{\log N}{2k^2\log_3N}.
\]
Moreover, choosing \(b=1+\varepsilon/2\) in \eqref{eq:rankin-block}, and
using
\[
 \frac{J_k}{2}+1>
 \left(1+\frac{\varepsilon}{2}\right)
 \frac{\log N}{2k^2\log_3N},
\]
gives
\[
b^{-{J_k}/{2}-1} \prod_{p\in\cP_k}\left(1+(b-1)\frac{V_p}{D_p}\right)\le \exp\!\left(
 -\left(b\log b-b+1+o(1)\right)\frac{\log N}{2k^2\log_3N}
 \right).
\]
Since \(b\log b-b+1>0\), the fraction of \(U\) lost by imposing all block
restrictions is
\begin{equation}
 \frac{1}{U}\sum_{\substack{ m,n\mid W^2,\ m\mid n,\ \mu^2(n/m)=1\\
m\notin\mathcal M\ \text{or}\ n\notin\mathcal M}}
\frac{\lambda_{\phi\times\phi}(n/m)\,\beta(m)\beta(n)}
{\sqrt{n/m}}\ll J\exp\!\left(-c_\varepsilon
 \frac{\log N}{J^2\log_3N}\right),
 \label{eq:block-loss}
\end{equation}
where \(c_\varepsilon>0\) is a fixed constant that depends on $\varepsilon$. Put \(\eta=\left({\log_2 N}\right)^{-1}\). We use
\[
 \mathbf{1}_{\{\frac{n}{m}>\e^{{B}/{2}}\}}
 \leq
 \e^{-{\eta B}/{2}}\left(\frac{n}{m}\right)^\eta.
\]
Rankin’s trick multiplies the local contributions from \((0,1)\) to \((1,2)\) by \(p^\eta\), giving
\begin{align*}
  \frac{1}{U}\sum_{\substack{m,n\mid W^2,\ m\mid n\\\mu^2(n/m)=1,\ n/m>e^{B/2}}}&  \frac{\lambda_{\phi\times\phi}(n/m)
\beta(m)\beta(n)}{\sqrt{n/m}} \\
&\qquad\leq
\frac{e^{-\eta B/2}}{U}\sum_{\substack{m,n\mid W^2,\ m\mid n\\
\mu^2(n/m)=1}}\left(\frac{n}{m}\right)^\eta\frac{\lambda_{\phi\times\phi}(n/m)\beta(m)\beta(n)}{\sqrt{n/m}}.
\end{align*}
Then, by \eqref{eq:U}, the right-hand side equals
\begin{align}
     \e^{-{\eta B}/{2}} \prod_{p\in\cP}& \left(1+\frac{2\lambda_{\phi\times\phi}(p)g(p)(p^\eta-1)}
      {\sqrt p\,D_p}\right) \nonumber\\
      &\qquad\leq \exp\!\left( -\frac{\eta B}{2} +\sum_{p\in\cP}
 \frac{2\lambda_{\phi\times\phi}(p)g(p)(p^\eta-1)}{\sqrt p\,D_p} \right)\nonumber \\
 &\qquad\leq\exp\!\left( -\frac{B}{2\log_2 N} +O\!\left(\sqrt{\frac{\log N\,\log_3 N}{\log_2 N}}\right) \right),
 \label{eq:long-ratio-loss}
\end{align}
where we have used \eqref{eq:cross-total}, $D_p\geq 1$, and $p^\eta\ll 1$ for $p\in\mathcal P$.
  Combining \eqref{eq:block-loss} and \eqref{eq:long-ratio-loss}, we obtain
\[
 S_{1/2}^{*}(\cM,\lambda_{\phi\times\phi};\beta)=(1+o(1))U.
\]
Finally, by Lemma \ref{lem:M-size} and \eqref{eq:U},
\[
 \begin{aligned}
 S_{1/2}^{*}(\cM,\lambda_{\phi\times\phi};\beta)
 &\geq(1+o(1))\prod_{p\in\cP}
 \left(1+\frac{2\lambda_{\phi\times\phi}(p)g(p)}{\sqrt p\,(1+2g(p)^2)}\right)\sum_{m\in\cM}\beta(m)^2\\
 &=(1+o(1))\exp\!\left(
 (1+o(1))\sum_{p\in\cP}\frac{2\lambda_{\phi\times\phi}(p)g(p)}{\sqrt p}
 \right)\sum_{m\in\cM}\beta(m)^2.
 \end{aligned}
\]
In the last step we used \eqref{eq:g-small} and \eqref{eq:cross-small} and \(\log(1+x)=x+O(x^2)\) as \(x\to0\). The result now follows from \eqref{eq:cross-total}.
\end{proof}

\subsection{Construction of the resonator}

Following \cite{BondarenkoSeip2017,deLaBretecheTenenbaum2019,LiSongYangZhao2026},
for each integer \(j\geq0\), define
\[
 \mathcal N_j
 =\cM\cap
 \left[
 \left(1+\frac{\log T}{T}\right)^j,
 \left(1+\frac{\log T}{T}\right)^{j+1}
 \right).
\]
For every nonempty \(\mathcal N_j\), let
\(h_j=\min\mathcal N_j\), and let \(\mathcal H\) denote the set of all such
\(h_j\).  Define
\[ r(h_j)=\left(\sum_{m\in\mathcal N_j}\beta(m)^2\right)^{1/2},
 \qquad  R(t)=\sum_{h\in\mathcal H}\frac{r(h)}{h^{it}}.\]
It is easy to see that
\[ \sum_{h\in\mathcal H}r(h)^2=\sum_{m\in\cM}\beta(m)^2.\]
By Cauchy-Schwarz and Lemma~\ref{lem:M-size},
\begin{equation}
 \lvert R(t)\rvert^2\leq R(0)^2
 \leq N\sum_{m\in\cM}\beta(m)^2.
 \label{eq:R-bound}
\end{equation}

Let $\Phi(t)=e^{-t^2/2}$, so that $\widehat{\Phi}(\xi)=\sqrt{2\pi}\Phi(\xi)$. We consider the following two moments:
\[ M_1(T)
 =\int_{\R}\lvert R(t)\rvert^2
 \Phi\!\left(\frac{t\log T}{T}\right)\,\dd t\quad \text{and}\quad M_2(T)
 =\int_{\R}P(t)\lvert R(t)\rvert^2
 \Phi\!\left(\frac{t\log T}{T}\right)\,\dd t.\]
The following lemma estimates these two moments.
\begin{lemma}
\label{lem:resonance-moments}
As \(T \to \infty\), we have
\begin{align}
 M_1(T)
 &\asymp\frac{T}{\log T}\sum_{m\in\cM}\beta(m)^2,
 \label{eq:M1}\\
 M_2(T)
 &\gg\frac{T}{\log T}S_{1/2}^{*}(\cM,\lambda_{\phi\times\phi};\beta).
 \label{eq:M2}
\end{align}
In particular, \(M_2(T)\) is a nonnegative real number.
\end{lemma}

\begin{proof}
For \(M_1(T)\), expanding $\lvert R(t)\rvert^2$ yields that
\[M_1(T)=\sqrt{2\pi}\frac{T}{\log T}
  \sum_{h,h'\in\mathcal H}r(h)r(h')
  \Phi\!\left(\frac{T}{\log T}\log\frac{h}{h'}\right).\]
A lower bound is obtained from the diagonal terms, that is,
\[
M_1(T)\geq \frac{\sqrt{2\pi}T}{\log T}\sum_{h\in\mathcal H}r(h)^2
= \frac{\sqrt{2\pi}T}{\log T}\sum_{m\in\mathcal M}\beta(m)^2.
\]
On the other hand, if \(h_i\in\mathcal N_i\) and \(h_j\in\mathcal N_j\), then
\[
 \left|\log\frac{h_i}{h_j}\right|
 \geq (\lvert i-j\rvert-1)_+
 \log\!\left(1+\frac{\log T}{T}\right),
\]
where \(x_+=\max(x,0)\). Plainly, we have
\[
 \Phi\!\left(\frac{T}{\log T}\log\frac{h_i}{h_j}\right)
 =\exp\!\left(
 -\frac{1}{2}\left(\frac{T}{\log T}\log\frac{h_i}{h_j}\right)^2
 \right)
 \leq \exp\!\left(-\frac{(\lvert i-j\rvert-1)_+^2}{8}\right).
\]  
Furthermore, it follows that
\[M_1(T)\leq \frac{\sqrt{2\pi}T}{2\log T}\sum_{h_i,h_j\in\mathcal H}
\bigl(r(h_i)^2+r(h_j)^2\bigr)\exp\!\left(-\frac{(|i-j|-1)_+^2}{8}\right)\ll \frac{T}{\log T}\sum_{m\in\mathcal M}\beta(m)^2,\]
which completes the proof of \eqref{eq:M1}.

Similarly, using the definition of \(P(t)\) and expanding \(|R(t)|^2\), we get
\begin{equation}
 M_2(T)
 =\frac{\sqrt{2\pi}T}{\log T}
 \sum_{k\geq1}\frac{\lambda_{\phi\times\phi}(k)\widehat K(\log k)}{\sqrt k}
 \sum_{h,h'\in\mathcal H}r(h)r(h')
 \Phi\!\left(\frac{T}{\log T}\log\frac{kh}{h'}\right).
 \label{eq:M2-expanded}
\end{equation}
All the terms on the right-hand side are non-negative. Fix \(k,i,j\) and consider pairs \(m\in\mathcal N_i\), \(n\in\mathcal N_j\) such that \(km=n\). The definitions of \(h_i,h_j\) give
\[
 \left|\log\frac{kh_i}{h_j}\right|
 =\left|\log\frac{h_i}{m}-\log\frac{h_j}{n}\right|
 \leq\log\!\left(1+\frac{\log T}{T}\right).
\]
Thus,
\[
\Phi\!\left(\frac{T}{\log T}\log\frac{kh_i}{h_j}\right)
=\exp\!\left(-\frac12\left(\frac{T}{\log T}\log\frac{kh_i}{h_j}\right)^2\right)
\geq e^{-1/2}.
\] 
Moreover, by the Cauchy-Schwarz inequality and the injectivity of
$m\mapsto km$ for fixed $k$, we have
\[r(h_i)r(h_j)=
\left(\sum_{m\in\mathcal N_i}\beta(m)^2\right)^{1/2}
\left(\sum_{n\in\mathcal N_j}\beta(n)^2\right)^{1/2}\geq
\sum_{\substack{m\in\mathcal N_i,\ n\in\mathcal N_j\\km=n}}
\beta(m)\beta(n).\]
Retaining in \eqref{eq:M2-expanded} only the terms corresponding to
such pairs with \(\mu^2(k)=1\) and \(\log k\leq B/2\), for which
\(\widehat K(\log k)=1\), gives
\[
 M_2(T)
 \gg\frac{T}{\log T}
 \sum_{\substack{m,n\in\cM,\ m\mid n\\
                  \mu^2(n/m)=1,\ \log(n/m)\leq B/2}}
 \frac{\lambda_{\phi\times\phi}(n/m)\beta(m)\beta(n)}{\sqrt{n/m}}.
\]
\end{proof}
The quotient $M_2(T)/M_1(T)$ will be used to establish the desired lower bound in the next section. By Lemma \ref{lem:resonance-moments}, we have
\[
\frac{M_2(T)}{M_1(T)}\gg \frac{S_{1/2}^{*}(\mathcal M,\lambda_{\phi\times\phi};\beta)}{\displaystyle\sum_{m\in\mathcal M}\beta(m)^2}.
\]
Together with Proposition \ref{prop:weighted-subsum}, this yields
\begin{equation}
 \frac{M_2(T)}{M_1(T)} \geq \exp\!\left(\bigl(2(1-\varepsilon)+o(1)\bigr)
 \sqrt{\frac{\log N\log_3N}{\log_2N}} \right).
 \label{eq:moment-ratio}
\end{equation}

\section{Proof of Theorem \ref{thm:main}}

Assume first that $0<\delta<1$. We split the integral defining \(M_2(T)\) into the regions
\(\lvert t\rvert\leq2T^\delta\),
\(2T^\delta<\lvert t\rvert<T/2\), and \(\lvert t\rvert\geq T/2\). First, by \eqref{eq:P-bound} and \eqref{eq:R-bound}, we have
\begin{align*}
    \int_{\lvert t\rvert\leq2T^\delta} \lvert P(t)\rvert\lvert R(t)\rvert^2
 \Phi\!\left(\frac{t\log T}{T}\right)\,\dd t\ll T^{\delta+o(1)}N\sum_{m\in\cM}\beta(m)^2=o\!\left(\frac{T}{\log T}\sum_{m\in\cM}\beta(m)^2\right).
\end{align*}
Similarly, the rapid decay of \(\Phi\) gives
\[    \int_{\lvert t\rvert\geq T/2} \lvert P(t)\rvert\lvert R(t)\rvert^2  \Phi\!\left(\frac{t\log T}{T}\right)\,\dd t=o\!\left(\frac{T}{\log T}\sum_{m\in\cM}\beta(m)^2\right). \]
By \eqref{eq:M1}, both contributions are \(o(M_1(T))\). For the
remaining range, Lemma \ref{lem:localization} gives
\[
 \int_{2T^\delta<\lvert t\rvert<T/2}
 \lvert P(t)\rvert\lvert R(t)\rvert^2
 \Phi\!\left(\frac{t\log T}{T}\right)\,\dd t
 \ll
 \left(
 \max_{T^\delta\leq u\leq T}
 \left|L\!\left(\frac{1}{2}+iu,\phi\times\phi\right)\right|+o(1)
 \right)M_1(T).
\]
Since \(M_2(T)\) is non-negative, by \eqref{eq:moment-ratio}, $M_2(T)/M_1(T)\to\infty$, we obtain
\[ \max_{T^\delta\leq t\leq T}
 \left|L\!\left(\frac{1}{2}+it,\phi\times\phi\right)\right|
 \gg\frac{M_2(T)}{M_1(T)}.\]
It follows from \eqref{eq:moment-ratio} that
\[
 \log\max_{T^\delta\leq t\leq T}
 \left|L\!\left(\frac{1}{2}+it,\phi\times\phi\right)\right|
 \geq
 \bigl(2(1-\varepsilon)+o(1)\bigr)
 \sqrt{\frac{\log N\log_3N}{\log_2N}}.
\]
As \(N=\lfloor T^{1-\delta-\varepsilon}\rfloor\), we have
\[
    \liminf_{T\to\infty} \left(\log\max_{T^\delta\leq t\leq T}
\left|L\!\left(\frac{1}{2}+it,\phi\times\phi\right)\right|\right)\bigg/\left(\sqrt{\frac{\log T \log_3 T}{\log_2 T}}\right) \geq 2(1-\varepsilon)\sqrt{1-\delta-\varepsilon}.
\]
Letting \(\varepsilon\to0^+\) proves Theorem~\ref{thm:main} for \(0<\delta<1\). The case $\delta=0$ then follows by monotonicity and letting $\delta\to0^+$.

\section{Proof of Corollary~\ref{cor:alternative}}

By Theorem \ref{thm:main} and \eqref{eq:threshold}, and the factorization \(L(s,\phi\times\phi)=\zeta(s)L(s,\sym^2\phi)\), for every sufficiently large \(T\), there exists $t\in[T^\delta,T]$ such that
\[\log\left|L\left(\frac12+it,\sym^{2}\phi\right)\right| +\log\left|\zeta\left(\frac12+it\right)\right|>(a+b)\sqrt{\frac{\log T\log_3 T}{\log_2 T}}.\]
Consequently, at least one of the two alternatives in \eqref{eq:alternative} must hold. This completes the proof.

\begingroup
\small
\noindent
\begin{minipage}[t]{0.48\linewidth}
  \raggedright
  \textbf{Feng Chen}\\
  School of Mathematical Sciences, Shenzhen University, 
Shenzhen, Guangdong 518060, \\
P. R. China \\
  \textit{Email}\enspace
  \href{mailto:author.a@example.com}{\nolinkurl{chenfeng2306@163.com}}
\end{minipage}\hfill%
\begin{minipage}[t]{0.48\linewidth}
  \raggedright
  \textbf{Shengbo Zhao}\textsuperscript{*} (Corresponding author)\\
  School of Mathematical Sciences, Key Laboratory of Intelligent Computing and Applications (Tongji University), Ministry of Education, Tongji University, Shanghai 200092, P. R. China   \\
  \textit{Email}\enspace
  \href{mailto:author.b@example.com}{\nolinkurl{shengbozhao@hotmail.com}}
\end{minipage}\par
\endgroup

\begingroup
\small
\begin{thebibliography}{99}

\bibitem{Aistleitner2016}
C. Aistleitner, 
\emph{Lower bounds for the maximum of the Riemann zeta function along vertical lines},
Math. Ann. (1--2) \textbf{365} (2016), 473--496.

\bibitem{AistleitnerPankowski2017}
C.~Aistleitner and \L.~Pa\'nkowski,
\emph{Large values of \(L\)-functions from the Selberg class},
J. Math. Anal. Appl. \textbf{446} (2017), 345--364.

\bibitem{BondarenkoEtAl2023}
A.~Bondarenko, P.~Darbar, M.~V.~Hagen, W.~Heap and K.~Seip,
\emph{A dichotomy for extreme values of zeta and Dirichlet \(L\)-functions},
Bull. Lond. Math. Soc. \textbf{55} (2023), 2963--2975.

\bibitem{BondarenkoSeip2017}
A.~Bondarenko and K.~Seip,
\emph{Large greatest common divisor sums and extreme values of the Riemann
zeta function},
Duke Math. J. \textbf{166} (2017), 1685--1701.

\bibitem{BondarenkoSeip2018}
A.~Bondarenko and K.~Seip,
\emph{Extreme values of the Riemann zeta function and its argument},
Math. Ann. \textbf{372} (2018), 999--1015.

\bibitem{CuiYang2022}
C.~Cui and Q.~Yang,
\emph{Extreme values of the Rankin--Selberg \(L\)-functions},
Bull. Aust. Math. Soc. \textbf{106} (2022), 408--418.

\bibitem{deLaBretecheTenenbaum2019}
R.~de la Bret\`eche and G.~Tenenbaum,
\emph{Sommes de G\'al et applications},
Proc. Lond. Math. Soc. (3) \textbf{119} (2019), 104--134.

\bibitem{Dixit2021}
A.~B.~Dixit, K.~Mahatab,
\emph{Large values of $L$-functions on the $1$-line},
Bull. Aust. Math. Soc. \textbf{103} (2021), 230--243.


\bibitem{HeapLi2024}
W. Heap and J. Li,
\emph{Simultaneous extreme values of zeta and $L$-functions},
Math. Ann. \textbf{390} (2024), 6355--6397.

\bibitem{Hilberdink2009}
T. Hilberdink, 
\emph{An arithmetical mapping and applications to $\Omega$-results for the Riemann zeta function},
Acta Arith. (4) \textbf{139} (2009), 341--367.

\bibitem{IwaniecKowalski2004}
H.~Iwaniec and E.~Kowalski,
\emph{Analytic Number Theory},
American Mathematical Society Colloquium Publications, vol.~53,
American Mathematical Society, Providence, RI, 2004.




\bibitem{LiSongYangZhao2026}
Z.~Li, Y.~Song, Q.~Yang and S.~Zhao,
\emph{Extreme values of derivatives of the Dedekind zeta function of a
cyclotomic field},
J. Aust. Math. Soc. (2026), published online, 1--27.

\bibitem{LuoZhou2019}
W.~Luo and F.~Zhou,
\emph{On the Hecke eigenvalues of Maass forms},
Amer. J. Math. \textbf{141} (2019), 485--501.

\bibitem{Montgomery1977}
H.~L.~Montgomery,
\emph{Extreme values of the Riemann zeta function},
Comment. Math. Helv. \textbf{52} (1977), 511--518.

\bibitem{Peyrot2020}
A.~Peyrot, 
\emph{Large values of Hecke--Maass $L$-functions with prescribed argument},
Int. J. Number Theory (1) \textbf{16} (2020), 173--206.

\bibitem{Soundararajan2008}
K.~Soundararajan,
\emph{Extreme values of zeta and \(L\)-functions},
Math. Ann. \textbf{342} (2008), 467--486.

\end{thebibliography}
\endgroup
\end{document}